\documentclass[11pt,reqno]{amsart}
\usepackage{amsmath,amssymb,amsthm}
\usepackage[a4paper,hmargin=31mm,vmargin=28mm]{geometry}
\usepackage[colorlinks=true,citecolor=blue,linkcolor=blue,urlcolor=blue,pdfauthor={Chang-Yu Guo and Hong-Yu Wang},pdftitle={Gromov hyperbolicity of the Kobayashi distance via uniform spaces}]{hyperref}

\numberwithin{equation}{section}
\allowdisplaybreaks[2]
\newtheorem{theorem}{Theorem}[section]
\newtheorem{proposition}[theorem]{Proposition}
\newtheorem{lemma}[theorem]{Lemma}
\newtheorem{corollary}[theorem]{Corollary}
\theoremstyle{remark}
\newtheorem{remark}[theorem]{Remark}
\newtheorem*{unnumberedremark}{Remark}
\theoremstyle{definition}
\newtheorem{definition}{Definition}[section]
\newcommand{\C}{\mathbb C}
\newcommand{\R}{\mathbb R}

\newcommand{\Om}{\Omega}
\newcommand{\dist}{\operatorname{dist}}
\newcommand{\dd}{\,\mathrm d}
\newcommand{\Rea}{\operatorname{Re}}
\newcommand{\kOm}{\kappa_\Omega}
\newcommand{\KOm}{K_\Omega}
\newcommand{\dv}{\delta_\Omega}

\begin{document}
\title[The Kobayashi distance via uniform spaces]{Gromov hyperbolicity of the Kobayashi distance via uniform spaces}
\author[Chang-Yu Guo]{Chang-Yu Guo}
\address[Chang-Yu Guo]{Research Center for Mathematics and Interdisciplinary Sciences, Shandong University, Qingdao, P. R. China; and Department of Physics and Mathematics, University of Eastern Finland, Joensuu, Finland}
\email{changyu.guo@sdu.edu.cn}

\author[Hong-Yu Wang]{Hong-Yu Wang}
\address[Hong-Yu Wang]{Key Laboratory of Mathematics and Information Networks(Beijing University of Posts and Telecommunications), Ministry of Education; School of Mathematical Sciences, Beijing University of Posts and Telecommunications, Beijing, P. R. China}
\email{wanghyu@bupt.edu.cn}

\subjclass[2020]{32F45, 32T25, 30L05, 53C23}
\keywords{Kobayashi distance, Gromov hyperbolicity, uniform spaces, finite D'Angelo type}
\date{}
\thanks{Both authors are supported by the Young Scientist Program of the Ministry of Science and Technology of China (No.~2021YFA1002200). Guo is also supported by NSFC (No.~12671095) and the Taishan Scholar Project. The corresponding author Wang is supported by NSFC (No.~12471084)}

\begin{abstract}
Let \(\Om\subset\C^n\), \(n\ge2\), be a bounded domain, and let
\(d_\alpha\) be the length metric induced by
\(\delta_\Om^\alpha\kappa_\Om\), where \(\delta_\Om\) is the
Euclidean boundary distance and \(\kappa_\Om\) is the infinitesimal
Kobayashi metric. If \(\Om\) has \(C^\infty\)-smooth boundary and
is either convex of finite D'Angelo type or pseudoconvex of finite
D'Angelo type with Levi corank at most one, we prove that
\((\Om,d_\alpha)\) is uniform for every sufficiently small
\(\alpha>0\), and that its quasihyperbolic distance is bi-Lipschitz
equivalent to the Kobayashi distance. This gives an alternative
proof of Gromov hyperbolicity for these domains through the theory
of uniform spaces.
\end{abstract}

\maketitle

\section{Introduction}

Gromov hyperbolicity provides a coarse metric framework for studying spaces with features of negative curvature. For geodesic metric spaces, it is characterized by the uniform thinness of geodesic triangles: there exists a constant \(\delta\geq 0\) such that each side of every geodesic triangle lies in the \(\delta\)-neighborhood of the other two sides \cite{Gromov,BH}. This characterization allows one to study large-scale geometric properties associated with negative curvature without reference to a particular differential structure.

The quasihyperbolic metric connects Gromov hyperbolicity
with the geometry of domains. Let \((X,d)\) be an incomplete, locally compact length space, and let \(\overline X^d\) denote its metric completion. Define the boundary distance by
\[
\delta_d(x)=\operatorname{dist}_d(x,\overline X^d\setminus X),
\qquad x\in X.
\]
The associated quasihyperbolic distance is defined by
\[
k_d(x,y)=\inf_{\gamma:x\leadsto y}
\int_\gamma\frac{\mathrm ds_d}{\delta_d},
\]
where the infimum is taken over all rectifiable curves in \(X\)
joining \(x\) to \(y\). In this setting, Bonk,
Heinonen and Koskela \cite{BHK} proved that the
quasihyperbolic metric of a locally compact uniform space
is Gromov hyperbolic. Here, a length space is called
uniform if each pair of points admits a curve with
controlled total length and controlled subarc lengths
relative to metric boundary distance; see
Section~\ref{sec:uniform}. A rich theory has been developed in this area,
including geometric characterizations of Gromov
hyperbolicity and various results on the geometry
of quasihyperbolic geodesics; see, for instance,
\cite{BB4,KLM,HSX,BuckleyHerron,Guo2015,GGH,GuoI,GuoIII,
HuangRasilaWangZhou}.

A similar connection between boundary geometry and
Gromov hyperbolicity arises for the Kobayashi distance
in several complex variables. Balogh and Bonk \cite{BB}
established Gromov hyperbolicity on bounded strongly pseudoconvex
domains with \(C^2\) boundary. In the convex setting,
Zimmer \cite{Zim16} characterized Gromov hyperbolicity of
smoothly bounded domains by finite D'Angelo type.
For smoothly bounded pseudoconvex domains of finite
D'Angelo type, Fiacchi \cite{Fiacchi} proved Gromov hyperbolicity
in \(\C^2\), and Zhang \cite{ZhangGH} extended this result
to domains whose boundary has Levi corank at most one.
From a more general metric perspective, Wang and Zimmer
\cite{WZ} developed a criterion for Gromov hyperbolicity
based on the expansion of infinitesimal metrics near
the boundary.

One of the aims of this paper is to highlight the close connections, both in results and methods, between the classical theory of Gromov hyperbolicity of the quasihyperbolic metric in geometric function theory and the more recent developments on Gromov hyperbolicity of the Kobayashi distance in several complex variables.
\begin{definition}
Let \(\Om\subset\C^n\) be a bounded
domain and let \(\kOm\) for its infinitesimal
Kobayashi metric. For \(\alpha>0\), we define the \textbf{weighted Kobayashi distance}:
\begin{equation}\label{eq:power}
 d_\alpha(x,y)
 :=\inf_{\gamma}
 \int_0^1 \dv(\gamma(t))^\alpha
 \kOm(\gamma(t);\gamma'(t))\,\dd t,
\end{equation}
where \(\dv(z)=\dist(z,\partial\Om)\) and the infimum is taken over all absolutely continuous
curves $\gamma:[0,1]\to\Omega$ satisfying
$\gamma(0)=x$ and $\gamma(1)=y$. 
\end{definition}
Our main result is the following.
\begin{theorem}\label{thm:main}
Let \(\Om\subset\C^n\), \(n\ge2\), be a bounded domain with
\(C^\infty\)-smooth boundary of finite D'Angelo type. Suppose that
\(\Om\) is convex, or that \(\Om\) is pseudoconvex and its
boundary has Levi corank at most one. Then, for every
sufficiently small \(\alpha>0\), \((\Om,d_\alpha)\) is
uniform and its quasihyperbolic distance \(k_{d_\alpha}\)
is bi-Lipschitz equivalent to the Kobayashi distance
\(\KOm\).
\end{theorem}

By \cite[Theorem 3.6]{BHK}, the quasihyperbolic metric
of a uniform space is Gromov hyperbolic.
Combining this result with Theorem~\ref{thm:main} therefore
gives an alternative proof, through the theory of uniform
spaces, of the hyperbolicity results of Zimmer
\cite{Zim16}, Fiacchi \cite{Fiacchi} and Zhang
\cite{ZhangGH}.

\begin{corollary}\label{cor:hyperbolicity}
For every domain \(\Om\) in Theorem~\ref{thm:main}, the
space \((\Om,\KOm)\) is Gromov hyperbolic.
\end{corollary}
Moreover, we obtain the following distance and boundary
estimates.
\begin{theorem}\label{thm:distance}
Let \(\Om\subset\C^n\), \(n\geq2\), be a bounded convex domain with
\(C^2\) boundary and Gromov hyperbolic Kobayashi distance.
For every sufficiently small \(\alpha>0\),
\begin{equation}\label{eq:additive}
 \KOm(x,y)=\frac1\alpha\log
 \frac{d_\alpha(x,y)+\max\{\dv(x),\dv(y)\}^\alpha}
      {(\dv(x)\dv(y))^{\alpha/2}}+O(1)
\end{equation}
uniformly for \(x,y\in\Om\). The extension of \(d_\alpha\)
to the Euclidean boundary satisfies
\begin{equation}\label{eq:visual}
 d_\alpha(p,q)\asymp\exp\bigl(-2\alpha(p\mid q)_o\bigr),
 \qquad p,q\in\partial\Om,
\end{equation}
where \((p\mid q)_o\) is the boundary Gromov product for
\(\KOm\), based at any fixed \(o\in\Om\).
\end{theorem}
\begin{remark}
The logarithmic form in \eqref{eq:additive} goes back to
the hyperbolic cone construction of Bonk and Schramm
\cite{BS}. It was subsequently used by Balogh and Bonk
\cite{BB} in their Kobayashi distance estimate on strongly
pseudoconvex domains, and later by Wang \cite{Wang} in
local distance estimates on convex domains of finite type.
\end{remark}

We next study length estimates for Kobayashi quasigeodesics.
In a simply connected proper plane domain, the classical Gehring--Hayman theorem \cite{GH} shows that a Poincar\'e
geodesic has Euclidean length bounded by a constant multiple
of the length of any competing curve with the same endpoints.
In the quasihyperbolic setting, Gehring and Osgood \cite{GO}
proved that geodesics in uniform domains are uniform curves.
This uniformity property extends to quasihyperbolic
quasigeodesics in uniform spaces \cite{BHK,Herron}. On the other hand,
 Liu, Wang and Zhou
\cite{LWZ} established Gehring--Hayman type estimates
for Kobayashi geodesics on bounded \(m\)-convex domains
with Dini-smooth boundary. Further results in this direction
can be found in \cite{LiuPuWang,LPWGH,NO}.
Kosi\'nski, Nikolov and Thomas \cite{KNT} proved a striking
linear Euclidean length estimate for Kobayashi geodesics
on bounded strongly pseudoconvex domains with
\(C^{2,\varepsilon}\) boundary. However, the following
theorem shows that this linear estimate does not extend
to quasigeodesics in general.

\begin{theorem}\label{thm:optimalHolder}
Let \(\Om\subset\C^n\), \(n\geq2\), be a bounded convex domain with
Gromov hyperbolic Kobayashi distance, and let
\(0<\beta\le1\). The following conditions are equivalent:
\begin{enumerate}
 \item For every \(M\ge1\), there exists \(C_M>0\) such
 that every \(M\)-quasigeodesic \(\gamma\) joining \(x\)
 to \(y\) satisfies
 \[
  \ell_{\mathrm{Euc}}(\gamma)\le C_M|x-y|^\beta.
 \]
 \item \(\delta_\Om(z;v)\lesssim\dv(z)^\beta\) for all
 \(z\in\Om\) and \(v\ne0\).
\end{enumerate}
\end{theorem}

\begin{unnumberedremark}
Zimmer \cite[Corollary 7.2]{ZimmerSubelliptic} proved
that every \(\mathbb C\)-properly convex domain whose
Kobayashi distance is Gromov hyperbolic is locally
\(m\)-convex for some \(m\ge1\). In particular, a bounded convex domain
with Gromov hyperbolic Kobayashi distance satisfies \((2)\) with
\(\beta=1/m\).
Liu, Pu and Wang \cite[Theorem 1.7]{LiuPuWang} subsequently proved
the implication \((2)\Rightarrow(1)\) on bounded \(m\)-convex domains with
Dini-smooth boundary and Gromov hyperbolic Kobayashi
distance.
\end{unnumberedremark}

\section{Uniform spaces}\label{sec:uniform}

Let \((X,d)\) be an incomplete, locally compact length space.
 We say that
\((X,d)\) is \(A\)-uniform if every pair of points
\(x,y\in X\) can be joined by a rectifiable curve \(\gamma\) such that
\begin{equation}\label{eq:uniform}
 \ell_d(\gamma)\le A d(x,y),\qquad
 \min\{\ell_d(\gamma[x,z]),\ell_d(\gamma[z,y])\}
                \le A\delta_d(z)
\end{equation}
for every \(z\in\gamma\).  \((X,d)\) is uniform if it is \(A\)-uniform for some
\(A\ge1\).

Let \(X\subset\mathbb R^N\) be a bounded Lipschitz domain
with a bi-Lipschitz collar neighborhood of its boundary,
parametrized by
\[
 \Phi:\partial X\times[0,2]\longrightarrow\overline X,
 \qquad p_t=\Phi(p,t),\quad p_0=p,
\]
such that \(\Phi(\partial X\times(0,2))\) is open in \(X\)
and \(E=X\setminus\Phi(\partial X\times(0,1))\) is compact
in \(X\). Define \(h:X\to(0,1]\) by \(h(p_t)=t\) for
\(0<t\le1\) and \(h=1\) on \(E\). Then \(h\) is locally
Lipschitz and \(h\asymp\delta_X\).

Let \(F:X\times\mathbb R^N\to[0,\infty)\) be continuous,
positive for \(v\ne0\), and positively homogeneous:
\[
F(z;tv)=|t|F(z;v),\qquad t\in\mathbb R.
\] 
Denote by \(d_F\) and \(d_{F,\alpha}\) the length distances
induced by \(F\) and \(h^\alpha F\), respectively.
For an absolutely continuous boundary curve \(p=p(u)\)
and fixed \(t\in(0,1]\), write
\(p_t(u)=\Phi(p(u),t)\) and set
\(F_t(p;p')=F(p_t;p_t')\). Thus \(F_t\) is the restriction
of \(F\) to curves on the level \(t\).

For \(z=\Phi(p,t)\), \(0<t\le1\), write
\(v=D\Phi_{(p,t)}(\xi,\tau)\), where
\(\xi\in T_p\partial X\) and \(\tau\in\mathbb R\).
We assume that
\begin{equation}\label{eq:split}
 \frac{|v|}{\delta_X(z)}
 \gtrsim F(z;v)
 \gtrsim \frac{|\tau|}{t}+F_t(p;\xi).
\end{equation}
The implicit constants are independent of \(p,t,\xi\)
and \(\tau\).

\begin{lemma}\label{lem:weighted-metric}
Under the assumptions above, for every \(\alpha>0\),
the metric \(d_{F,\alpha}\) has compact completion and
\begin{equation}\label{eq:comparison}
 \delta_{d_{F,\alpha}}\asymp \delta_X^\alpha,\qquad
 k_{d_{F,\alpha}}\asymp d_F.
\end{equation}
\end{lemma}

\begin{proof}
Since \(h^\alpha F\) is a continuous positive homogeneous density on \(X\),
the metric \(d_{F,\alpha}\) induces the Euclidean topology
on \(X\). By \eqref{eq:split}, along
every absolutely continuous curve
\(\gamma(u)=\Phi(p(u),t(u))\), in $X\setminus E$ we have
\[
 \left|\frac{\mathrm d}{\mathrm du}
 h(\gamma(u))^\alpha\right|
 =\alpha t(u)^{\alpha-1}|t'(u)|
 \lesssim h(\gamma(u))^\alpha
 F(\gamma(u);\gamma'(u)).
\]
Since \(h=1\) on \(E\), integration along curves gives
\begin{equation}\label{hhhh}
 |h(x)^\alpha-h(y)^\alpha|
 \lesssim d_{F,\alpha}(x,y).
\end{equation}
On the other hand, the bi-Lipschitz property 
and \eqref{eq:split} give
\(F(p_r;p_r')\lesssim r^{-1}\). Consequently,
\begin{equation}\label{eq:height}
 \ell_{d_{F,\alpha}}(p_{[s,t]})
 \lesssim\int_s^t r^{\alpha-1}\,\mathrm dr
 \lesssim t^\alpha-s^\alpha,
 \qquad 0<s\le t\le1.
\end{equation}
By \eqref{eq:height}, \(p_t\) converges in the
\(d_{F,\alpha}\)-completion as \(t\downarrow0\), uniformly
in \(p\in\partial X\). Since \(p\mapsto p_t\) is continuous
for each \(t>0\), the uniform convergence defines a
continuous map on \(\partial X\). Moreover, letting \(s\downarrow0\) in \eqref{eq:height} gives
\(\ell_{d_{F,\alpha}}(p_{[0,t]})\lesssim t^\alpha\),
where \(p_{[0,t]}\) denotes the limiting radial segment.
This estimate shows that the map, together with the identity on \(X\),
gives a continuous extension from \(\overline X\) to the
\(d_{F,\alpha}\)-completion. Since \(\overline X\) is
compact, its image is compact and hence closed. As this
image contains \(X\), which is dense in the completion,
the extension is onto. Therefore the completion is compact.

Since \(h^\alpha\) extends continuously as zero to the boundary
of the completion, by \eqref{hhhh}, we have
\(\delta_{d_{F,\alpha}}\gtrsim h^\alpha\).
 Conversely, \eqref{eq:height} gives
\(\delta_{d_{F,\alpha}}\lesssim h^\alpha\) hence \(\delta_{d_{F,\alpha}}\asymp h^\alpha\) on \(X\setminus E\).
On \(E\), the conclusion follows from compactness
of the completion and \(h=1\).

Finally, since \(\delta_{d_{F,\alpha}}\asymp h^\alpha\)
and the length element of \(d_{F,\alpha}\) is \(h^\alpha F\),
we have
\[
 \frac{\mathrm ds_{d_{F,\alpha}}}
 {\delta_{d_{F,\alpha}}}
\asymp \frac{h^\alpha F}{h^\alpha} \asymp F.
\]
Taking the infimum over all absolutely continuous curves
joining \(x\) and \(y\), we obtain
\[
 k_{d_{F,\alpha}}(x,y)\asymp d_F(x,y).
\]
\end{proof}

We next show that, under the geometric hypotheses of
Wang and Zimmer \cite[Theorems 1.1 and 3.1]{WZ},
the metric \(d_{F,\alpha}\) is uniform for sufficiently
small \(\alpha>0\). By
\cite[Theorem 3.6]{BHK}, its quasihyperbolic metric
\(k_{d_{F,\alpha}}\) is then Gromov hyperbolic.
In view of \eqref{eq:comparison}, this implies that
\(d_F\) is Gromov hyperbolic as well.
We note that Wang and Zimmer establish Gromov
hyperbolicity under the same geometric hypotheses
by proving a linear isoperimetric inequality.
Our approach provides an alternative route through
the construction of a uniform length metric.

\begin{proposition}\label{prop:collar}
Suppose that for some \(0<\lambda\le1\),
\begin{equation}\label{eq:expansion}
 F_T(p;v)\lesssim(t/T)^\lambda F_t(p;v),
 \qquad 0<t\le T\le1.
\end{equation}
Then \((X,d_{F,\alpha})\) is uniform for every
\(0<\alpha\le\lambda\).
\end{proposition}

\begin{proof}
Fix \(0<\alpha\le\lambda\), for \(0<T\le1\), define the projection
\[
 P_T(p_t)=p_{\max\{t,T\}},\qquad
 P_T|_E=\operatorname{id}.
\]
It is locally Lipschitz.
On the part of a curve
\(\gamma(u)=\Phi(p(u),t(u))\) where \(t(u)<T\),
the projected curve is \(u\mapsto\Phi(p(u),T)\), and its weighted
length element is \(T^\alpha F_T(p;p')\).
By \eqref{eq:expansion} and \eqref{eq:split},
\[
\begin{aligned}
 T^\alpha F_T(p;p')
 \lesssim T^\alpha(t/T)^\lambda F_t(p;p')
 = (t/T)^{\lambda-\alpha}t^\alpha F_t(p;p')
 \lesssim t^\alpha F(\gamma;\gamma').
\end{aligned}
\]
Elsewhere \(P_T\) leaves the curve unchanged. Integrating
along \(\gamma\), we obtain
\begin{equation}\label{eq:projection}
 \ell_{d_{F,\alpha}}(P_T\circ\gamma)\lesssim\ell_{d_{F,\alpha}}(\gamma),
\end{equation}
with a constant independent of \(T\) and \(\gamma\).
We now construct a uniform curve joining arbitrary
\(x,y\in X\), \(x\ne y\). Choose
\(
 T=\min\{1,d_{F,\alpha}(x,y)^{1/\alpha}\}.
\)
Let \(\gamma\) be a curve joining \(x\) and \(y\) such that
\(\ell_{d_{F,\alpha}}(\gamma)\le2d_{F,\alpha}(x,y)\) and put
\(x_T=P_T(x)\), \(y_T=P_T(y)\).
By \eqref{eq:projection},
\[
 \ell_{d_{F,\alpha}}(P_T\circ\gamma)\lesssim {d_{F,\alpha}}(x,y),
 \qquad h(P_T\circ\gamma)\ge T.
\]
Join \(x\) to \(x_T\) and \(y_T\) to \(y\) by the
corresponding radial segments. By \eqref{eq:height}, their lengths are
bounded by \(CT^\alpha\leq  C{d_{F,\alpha}}(x,y)\). Concatenating these
two radial segments with \(P_T\circ\gamma\), we obtain
a curve \(\Gamma\) joining \(x\) and \(y\) such that
\[
 \ell_{d_{F,\alpha}}(\Gamma)\lesssim {d_{F,\alpha}}(x,y).
\]
On the other hand, if \(z\) belongs
to either radial segment, \eqref{eq:height} gives
\[
 \min\{\ell_{d_{F,\alpha}}(\Gamma[x,z]),\ell_{d_{F,\alpha}}(\Gamma[z,y])\}
 \lesssim h(z)^\alpha\asymp\delta_{d_{F,\alpha}}(z).
\]
If \(z\in P_T\circ\gamma\), then \(h(z)\ge T\), and hence
\[
 \delta_{d_{F,\alpha}}(z)\gtrsim h(z)^\alpha
 \ge T^\alpha=\min\{1,{d_{F,\alpha}}(x,y)\}.
\]
Since the completion of \((X,{d_{F,\alpha}})\) is compact, its diameter
is finite. Consequently \({d_{F,\alpha}}(x,y)\lesssim T^\alpha\), and
therefore
\[
 \min\{\ell_{d_{F,\alpha}}(\Gamma[x,z]),\ell_{d_{F,\alpha}}(\Gamma[z,y])\}
 \le\ell_{d_{F,\alpha}}(\Gamma)
 \lesssim {d_{F,\alpha}}(x,y)
 \lesssim\delta_{d_{F,\alpha}}(z).
\]
 Hence
\((X,d_{F,\alpha})\) is uniform.
\end{proof}

\section{Proof of Theorem~\ref{thm:main}}
\label{sec:domains}

Throughout this section, we take \(X=\Omega\) and
\(F(z;v)=\kOm(z;v)\). We verify the geometric assumptions
\eqref{eq:split} and \eqref{eq:expansion} for the two classes
of domains appearing in Theorem~\ref{thm:main}. The convex
case follows from existing results of Wang and Zimmer \cite{WZ}, while
the pseudoconvex case relies on Cho's estimates \cite{Cho}.

\begin{lemma}\label{lem:domain-estimates}
Let \(\Om\subset\C^n\) be a bounded domain with
\(C^\infty\)-smooth boundary of finite D'Angelo type.
Suppose that either \(\Omega\) is convex, or \(\Omega\) is pseudoconvex and its Levi corank is at most one.
Then there exists a bi-Lipschitz collar neighborhood of
\(\partial\Om\) such that, for some \(0<\lambda\le1\),
the Kobayashi infinitesimal metric satisfies
\eqref{eq:split} and \eqref{eq:expansion}.
\end{lemma}

\begin{proof}
The convex case is entirely due to Wang and Zimmer \cite{WZ}. Translate a fixed interior
point to the origin and write
\(p_t=(1-\theta t)p\), where \(p\in\partial\Om\) and
\(\theta>0\) is sufficiently small. By
\cite[Section 6 and Lemma 6.3]{WZ}, this gives a
bi-Lipschitz collar neighborhood of \(\partial\Om\), with
\(\delta_\Om(p_t)\asymp t\). Then
\eqref{eq:split} and \eqref{eq:expansion} follow from
\cite[Proposition 5.1 and Lemmas 6.4--6.7]{WZ}.

We now consider the pseudoconvex case. Let
\(\Om\subset\C^n\), \(n\ge2\), be bounded and pseudoconvex,
with \(C^\infty\)-smooth boundary of finite D'Angelo type
and Levi corank at most one. Let \(\nu_p\) denote the
outward Euclidean unit normal. For sufficiently small
\(t>0\), the normal collar
\[
 \Phi(p,t)=p_t=p-t\nu_p,\qquad p\in\partial\Om,
\]
gives smooth coordinates near \(\partial\Om\), with
\(\delta_\Om(p_t)=t\). Its differential is
\[
 D\Phi(p,t)(v,a)=(I-tD\nu_p)v-a\nu_p.
\]
Set
\[
 F_t(p;v)=
 \kOm\bigl(p_t;(I-tD\nu_p)v\bigr),
 \qquad v\in T_p\partial\Om.
\]
We verify \eqref{eq:split} and \eqref{eq:expansion}
directly for \(F=\kOm\).

Fix a boundary point of D'Angelo type \(m\).
After shrinking a boundary patch, the Levi form has at
least \(n-2\) positive eigenvalues. Choose a smooth
defining function \(\rho\) and a smooth adapted complex
frame \(L_1,\ldots,L_n\), where \(L_1\) is the possibly
degenerate tangential direction, \(L_2,\ldots,L_{n-1}\)
span a positive definite subspace for the Levi form,
and \(L_n\) is the complex normal direction, normalized
by \(\partial\rho(L_n)=1\). Write \(A(z)v\) for the
coefficients of \(v\) in this frame, so that
\((A(z)v)_n=\partial\rho(z)v\).

Following Cho \cite[Theorem 1]{Cho}, the Kobayashi
metric satisfies
\begin{equation}\label{eq:Cho}
\begin{aligned}
 \kOm(p_t;v)\asymp{}
 \frac{|(A(p_t)v)_n|}{t}
 +|(A(p_t)v)_1|
 \sum_{\ell=2}^{m}
 \left(\frac{C_\ell(p_t)}{t}\right)^{1/\ell}
 +\sum_{j=2}^{n-1}
 \frac{|(A(p_t)v)_j|}{\sqrt t},
\end{aligned}
\end{equation}
where \(C_\ell\) are nonnegative locally Lipschitz
functions obtained from derivatives of the Levi form
in the weak tangential direction. By the comparison of
the special radii in \cite[Section 3]{ZhangGH}, the weak
directional weight satisfies
\(
 \sum_{\ell=2}^{m}
 \left(\frac{C_\ell(z)}{t}\right)^{1/\ell}
 \gtrsim t^{-1/m}
\)
on a sufficiently small collar. The same estimate holds
at the boundary with \(C_\ell(p)\) in place of
\(C_\ell(z)\).

For \(p\) in this patch, define
\begin{equation}\label{eq:frozen}
\begin{aligned}
 N_{p,t}(v)={}
 \frac{|(A(p)v)_n|}{t}
 +|(A(p)v)_1|
 \sum_{\ell=2}^{m}
 \left(\frac{C_\ell(p)}{t}\right)^{1/\ell}
 +\sum_{j=2}^{n-1}
 \frac{|(A(p)v)_j|}{\sqrt t}.
\end{aligned}
\end{equation}
Then \(N_{p,t}\) is a norm and, uniformly on a smaller
patch,
\begin{equation}\label{eq:normbounds}
 t^{-1/m}|v|\lesssim N_{p,t}(v)
 \lesssim t^{-1}|v|.
\end{equation}
Since \(A(p_t)-A(p)=O(t)\) and
\(C_\ell(p_t)-C_\ell(p)=O(t)\), the inequality
\[
 |a^{1/\ell}-b^{1/\ell}|
 \le |a-b|^{1/\ell},\qquad a,b\ge0,
\]
shows that replacing the coefficients at \(p_t\)
in \eqref{eq:Cho} by those at \(p\) produces an
error \(O(|v|)\). By \eqref{eq:normbounds}, this is
\(O(t^{1/m}N_{p,t}(v))\), and hence can be absorbed
for sufficiently small \(t\). Consequently,
\begin{equation}\label{eq:frozencomparison}
 \kOm(p_t;v)\asymp N_{p,t}(v).
\end{equation}

We next compare the normal and tangential components.
For \(v\in T_p\partial\Om\) and \(a\in\R\),
\(\partial\rho(p)v\) is purely imaginary, whereas
\(\partial\rho(p)\nu_p\) is positive real and bounded
away from zero. Thus the normal component of
\(N_{p,t}\) gives
\[
 N_{p,t}(v-a\nu_p)\gtrsim |a|/t.
\]
Also \(N_{p,t}(a\nu_p)\lesssim |a|/t\).
The triangle inequality therefore yields
\begin{equation}\label{eq:normal-split}
 N_{p,t}(v-a\nu_p)
 \asymp |a|/t+N_{p,t}(v).
\end{equation}

Moreover, since \(D\nu_p\) is uniformly bounded,
\eqref{eq:normbounds} gives
\[
 N_{p,t}(tD\nu_p v)\lesssim |v|
 \lesssim t^{1/m}N_{p,t}(v).
\]
It follows from \eqref{eq:normal-split} that
\[
 N_{p,t}\bigl((I-tD\nu_p)v-a\nu_p\bigr)
 \asymp |a|/t+N_{p,t}(v).
\]
Combining this with \eqref{eq:frozencomparison}, we obtain
\begin{equation}\label{eq:collar-comparison}
 \kOm\bigl(p_t;D\Phi(p,t)(v,a)\bigr)
 \asymp |a|/t+F_t(p;v).
\end{equation}
In particular,
\[
 F_t(p;v)\asymp N_{p,t}(v).
\]
Writing an absolutely continuous curve in collar
coordinates as \(\gamma(u)=p(u)_{t(u)}\), equation
\eqref{eq:collar-comparison} gives \eqref{eq:split}. 

It remains to verify \eqref{eq:expansion}. Each term
in \(N_{p,t}(v)\) is a nonnegative coefficient
independent of \(t\), multiplied by \(t^{-\beta}\)
for some \(\beta\ge1/m\). Hence
\[
 N_{p,T}(v)\le
 \left(\frac{t}{T}\right)^{1/m}N_{p,t}(v),
 \qquad 0<t\le T.
\]
Using \(F_t(p;v)\asymp N_{p,t}(v)\), we obtain
\[
 F_T(p;v)\lesssim
 \left(\frac{t}{T}\right)^{1/m}F_t(p;v).
\]

Finally, cover \(\partial\Om\) by finitely many boundary
patches as above, with local type bounds
\(m_1,\ldots,m_N\). Shrinking the common collar if
necessary, all local estimates hold for
\(0<t\le T\le t_0\), with uniform comparison constants
after taking their maximum. Set
\[
 m_0=\max_{1\le i\le N}m_i,
 \qquad \lambda=\frac1{m_0}.
\]
Since \(t/T\le1\), the local expansion estimates imply
\[
 F_T(p;v)\lesssim
 \left(\frac{t}{T}\right)^\lambda F_t(p;v)
\]
for every \(p\in\partial\Om\), \(v\in T_p\partial\Om\),
and \(0<t\le T\le t_0\). Thus
\eqref{eq:expansion} holds globally. This completes
the proof.

\end{proof}

\section{Gehring--Hayman inequality}\label{sec:lengths}

For later use, recall the Euclidean Hölder estimate for the weighted
Kobayashi distances on the domains under consideration. In the
pseudoconvex case it follows from Lemma~\ref{lem:domain-estimates};
in the convex case we use the bi-Lipschitz collar constructed in
\cite[Section 6]{WZ}. In either case, the collar estimates and
\(\kOm(z;v)\le |v|/\dv(z)\) give
\begin{equation}\label{eq:holder}
 d_\theta(x,y)\lesssim |x-y|^\theta,
 \qquad x,y\in\Om,\quad 0<\theta\le1.
\end{equation}
To see this, if \(|x-y|\le\max\{\dv(x),\dv(y)\}/2\),
the Euclidean segment \([x,y]\) lies in \(\Om\), and
\(\dv\) is comparable to \(\dv(x)\) along it. Integrating
\(\dv^\theta\kOm\) along this segment gives the estimate.
Otherwise, both boundary distances are bounded by
\(2|x-y|\). For \(|x-y|\) sufficiently small, join \(x\) and
\(y\) to a common collar level at depth comparable to \(|x-y|\)
by radial segments, and join the resulting points along that level.
The bi-Lipschitz property of the collar and the same upper bound
for \(\kOm\) show that the total weighted length is
\(O(|x-y|^\theta)\). For pairs with \(|x-y|\) bounded below,
the estimate follows from the boundedness of \(d_\theta\).

Write \(\delta=\dv\) and
\(\mathcal R(x,y)=\max\{\delta(x),\delta(y),|x-y|\}\).
For a quasigeodesic \(\gamma\), set
\[
 H_\gamma=\max_{z\in\gamma}\delta(z),\qquad
 L_\beta(\gamma)=\int_\gamma\delta^\beta\kOm\quad(\beta>0).
\]
In a uniform space, quasihyperbolic quasigeodesics are uniform
curves \cite[Theorem 2.10]{BHK} and \cite[Fact 3.1]{Herron}.
Applied to \((\Om,d_\alpha)\), this yields the following length estimates.

\begin{proposition}\label{prop:weighted}
Let \(\Om\) be either a bounded convex domain with
Gromov hyperbolic Kobayashi distance, or a bounded
pseudoconvex domain with \(C^\infty\)-smooth boundary
of finite D'Angelo type and Levi corank at most one.
Then there exists \(0<\lambda\le1\) such that, for every
\(0<\alpha\le\lambda\) and every \(M\)-quasigeodesic
\(\gamma\) joining \(x\ne y\), one has
\begin{equation}\label{eq:maxdepth}
 H_\gamma^\alpha\asymp
 \delta(x)^\alpha+\delta(y)^\alpha+d_\alpha(x,y).
\end{equation}
For every \(\beta>0\),
\begin{gather}
 L_\beta(\gamma)
 \asymp H_\gamma^{\beta-\alpha}d_\alpha(x,y)
 \lesssim \mathcal R(x,y)^{\beta-1}|x-y|,\label{eq:allweights}\\
 \min\bigl\{L_\beta(\gamma[x,z]),\,L_\beta(\gamma[z,y])\bigr\}
 \lesssim\delta(z)^\beta,\qquad z\in\gamma.\label{eq:allcigar}
\end{gather}
 In
particular, \(L_\alpha(\gamma)\asymp d_\alpha(x,y)\) and
\(L_1(\gamma)\lesssim |x-y|\).
\end{proposition}
\begin{proof}
In the pseudoconvex case, Lemma~\ref{lem:domain-estimates}
provides a bi-Lipschitz collar satisfying
\eqref{eq:split} and \eqref{eq:expansion}. In the convex
case, the generalized quasihyperbolic infinitesimal metric
with \(K=\mathbb C\) and \(k=1\) is bi-Lipschitz
 equivalent to \(\kOm\) by \cite[Example 1.4(3)]{WZ}.
The Gromov hyperbolicity assumption and
\cite[Theorem 1.5]{WZ} give the required power decay of the
directional boundary distances. The collar construction in
\cite[Section 6]{WZ}, together with
\cite[Lemmas 6.3--6.7]{WZ}, then gives a bi-Lipschitz
collar satisfying \eqref{eq:split} and
\eqref{eq:expansion} for the Kobayashi infinitesimal metric.
Thus, in either case, there is \(0<\lambda\le1\) such that
Lemma~\ref{lem:weighted-metric} and
Proposition~\ref{prop:collar} apply. Since
\(h\asymp\dv\), the resulting metric \(d_{F,\theta}\)
is bi-Lipschitz equivalent to \(d_\theta\). Hence
\((\Om,d_\theta)\) is uniform and
\(k_{d_\theta}\asymp\KOm\) whenever \(0<\theta\le\lambda\).
In particular, for the stated \(\alpha\), the curve
\(\gamma\) is a quasigeodesic for \(k_{d_\alpha}\), and
hence a uniform curve with respect to \(d_\alpha\) by
\cite[Fact 3.1]{Herron}. Parametrize it by
\(d_\alpha\)-arclength \(s\in[0,S]\). Then
\begin{equation}\label{ssss}
S\asymp d_\alpha(x,y),\qquad
\delta_{d_\alpha}(\gamma(s))
\gtrsim\min\{s,S-s\}.
\end{equation}
In particular,
\(\delta_{d_\alpha}(\gamma(S/2))\gtrsim S\), which gives
\(S\lesssim A\), where
\(A=\max_{s\in[0,S]}\delta_{d_\alpha}(\gamma(s))\).
Since \(A\ge\max\{\delta_{d_\alpha}(x),
\delta_{d_\alpha}(y)\}\), we have
\(\delta_{d_\alpha}(x)+\delta_{d_\alpha}(y)+S\lesssim A\).
Conversely, recall that the distance to any nonempty subset
of a metric space is 1-Lipschitz. Since \(\gamma\) is
parametrized by \(d_\alpha\)-arclength, the function
\(s\mapsto\delta_{d_\alpha}(\gamma(s))\) is also
1-Lipschitz. In particular,
\begin{equation}\label{sss}
A\le\delta_{d_\alpha}(x)+S.
\end{equation}
Hence
\(A\asymp\delta_{d_\alpha}(x)+\delta_{d_\alpha}(y)+S\).
Since \(\delta_{d_\alpha}\asymp\delta^\alpha\), this proves
\eqref{eq:maxdepth}.

Moreover, \eqref{eq:maxdepth} and \eqref{eq:holder} give
\[
H_\gamma^\alpha
\lesssim\delta(x)^\alpha+\delta(y)^\alpha
+|x-y|^\alpha
\lesssim\mathcal R(x,y)^\alpha.
\]
Thus \(H_\gamma\lesssim\mathcal R(x,y)\).
Put \(q=\beta/\alpha>0\). By the definition of
\(d_\alpha\), we have
\[
L_\beta(\gamma)\asymp
\int_0^S\delta_{d_\alpha}(\gamma(s))^{q-1}\,\dd s.
\]
We claim that
\[
\int_0^S\delta_{d_\alpha}(\gamma(s))^{q-1}\,\dd s
\asymp A^{q-1}S.
\]
If \(S\le A/2\), the 1-Lipschitz property implies that
\(\delta_{d_\alpha}(\gamma(s))\asymp A\) for all
\(s\in[0,S]\), and the claim follows. Otherwise,
\(S\asymp A\).

If \(q\ge1\), the upper bound follows directly from
\(\delta_{d_\alpha}(\gamma(s))\le A\). For the lower bound,
let \(s_0\in[0,S]\) satisfy
\(\delta_{d_\alpha}(\gamma(s_0))=A\).
By the 1-Lipschitz property,
\(\delta_{d_\alpha}(\gamma(s))\ge A/2\) whenever
\(|s-s_0|\le A/2\). Since \(S>A/2\), the intersection
of this interval with \([0,S]\) has length at least \(A/2\).
Consequently,
\[
\int_0^S\delta_{d_\alpha}(\gamma(s))^{q-1}\,\dd s
\ge \frac A2\left(\frac A2\right)^{q-1}
\asymp A^{q-1}S.
\]
If \(0<q<1\), the inequality
\(\delta_{d_\alpha}(\gamma(s))\le A\), together with
\(q-1<0\), gives the lower bound. For the upper bound,
\eqref{ssss} gives
\[
\begin{aligned}
\int_0^S\delta_{d_\alpha}(\gamma(s))^{q-1}\,\dd s
\lesssim\int_0^S\min\{s,S-s\}^{q-1}\,\dd s
=2\int_0^{S/2}t^{q-1}\,\dd t
=\frac{2^{1-q}}{q}S^q
\asymp A^{q-1}S.
\end{aligned}
\]
This proves the claim. Combining it with
\(A\asymp H_\gamma^\alpha\) and
\(S\asymp d_\alpha(x,y)\), we obtain
\(L_\beta(\gamma)\asymp
H_\gamma^{\beta-\alpha}d_\alpha(x,y)\).
To prove the second inequality in \eqref{eq:allweights},
choose \(0<\theta\le\min\{\beta,1,\lambda\}\).
Since \((\Om,d_\theta)\) is uniform and
\(k_{d_\theta}\asymp\KOm\), the curve \(\gamma\) is a
quasigeodesic for \(k_{d_\theta}\). The results of \cite[Theorem 2.10]{BHK} and
\cite[Fact 3.1]{Herron} on quasihyperbolic quasigeodesics
in uniform spaces therefore imply
\[
 L_\theta(\gamma)=\ell_{d_\theta}(\gamma)
 \lesssim d_\theta(x,y).
\]
We also have
\[d_\theta(x,y)\lesssim
\mathcal R(x,y)^{\theta-1}|x-y|.\]
Indeed, if
\(|x-y|\ge\max\{\delta(x),\delta(y)\}/2\), then
\(\mathcal R(x,y)\asymp|x-y|\), and the estimate follows
from \eqref{eq:holder} with exponent \(\theta\).
Otherwise, on the Euclidean line segment \([x,y]\), 
the 1-Lipschitz property of \(\delta\) gives
\(\delta(\zeta)\asymp\delta(x)\asymp\delta(y)
\asymp\mathcal R(x,y)\) for \(\zeta\in[x,y]\).
Integrating along this segment and using
\(\kOm(\zeta;v)\le |v|/\delta(\zeta)\), we obtain
\[
d_\theta(x,y)\lesssim
\mathcal R(x,y)^{\theta-1}|x-y|.
\]
Applying \eqref{eq:maxdepth},
we get \(H_\gamma\lesssim\mathcal R(x,y)\) as well. Thus we have
\[
\begin{aligned}
L_\beta(\gamma)
\le H_\gamma^{\beta-\theta}L_\theta(\gamma)
\lesssim H_\gamma^{\beta-\theta}d_\theta(x,y)
\lesssim\mathcal R(x,y)^{\beta-\theta}
\mathcal R(x,y)^{\theta-1}|x-y|
=\mathcal R(x,y)^{\beta-1}|x-y|,
\end{aligned}
\]which proves \eqref{eq:allweights}.

For \(s\le S/2\) and \(0<t\le s\), \eqref{ssss} and
the 1-Lipschitz property give
\[
t\lesssim\delta_{d_\alpha}(\gamma(t))
\le\delta_{d_\alpha}(\gamma(s))+s
\lesssim\delta_{d_\alpha}(\gamma(s)).
\]
If \(q\ge1\), it follows that
\[
\int_0^s\delta_{d_\alpha}(\gamma(t))^{q-1}\,\dd t
\lesssim s\,\delta_{d_\alpha}(\gamma(s))^{q-1}
\lesssim\delta_{d_\alpha}(\gamma(s))^q.
\]
If \(0<q<1\), \eqref{ssss} gives
\(\delta_{d_\alpha}(\gamma(t))^{q-1}\lesssim t^{q-1}\),
and hence
\[
\int_0^s\delta_{d_\alpha}(\gamma(t))^{q-1}\,\dd t
\lesssim s^q
\lesssim\delta_{d_\alpha}(\gamma(s))^q.
\]
For \(s\ge S/2\), applying the same argument to the
reversed parametrization gives
\(\int_s^S\delta_{d_\alpha}(\gamma(t))^{q-1}\,\dd t
\lesssim\delta_{d_\alpha}(\gamma(s))^q\),
which proves \eqref{eq:allcigar}.
\end{proof}

\begin{proof}[Proof of Theorem~\ref{thm:distance}]
Fix \(o\in\Om\). We use the following estimate; see, for example,
\cite[Theorem 2.2]{AbateAngular}:
\begin{equation}\label{eq:radialsharp}
 \KOm(o,z)=\frac12\log\frac1{\delta_{\Omega}(z)}+O(1),\qquad z\in\Om.
\end{equation}
Let \(\gamma\) be a Kobayashi geodesic from \(x\) to \(y\).
The thin-triangle property gives
\[
 (x\mid y)_o=\inf_{z\in\gamma}\KOm(o,z)+O(1)
 =\frac12\inf_{z\in\gamma}\log\frac1{\delta_{\Omega}(z)}+O(1)
 =-\frac12\log H_\gamma+O(1),
\]
where \((x\mid y)_o=\frac12(\KOm(o,x)+\KOm(o,y)-\KOm(x,y))\);
see \cite[Chapter III.H]{BH}. Combining \eqref{eq:radialsharp}
with \eqref{eq:maxdepth} yields
\begin{equation}\label{eq:productmetric}
 \exp\bigl(-2\alpha(x\mid y)_o\bigr)
 \asymp H_\gamma^\alpha
 \asymp d_\alpha(x,y)+\max\{\delta_{\Omega}(x),\delta_{\Omega}(y)\}^\alpha.
\end{equation}
Taking logarithms in \eqref{eq:productmetric} and using
\eqref{eq:radialsharp} in the definition of the Gromov product
proves \eqref{eq:additive}.
For distinct \(p,q\in\partial\Om\), letting \(x\to p\) and
\(y\to q\) in \eqref{eq:productmetric} and taking the
supremum over all such sequences gives \eqref{eq:visual}.
\end{proof}

Let \(\Om\) be a bounded convex domain. For \(z\in\Om\) and
\(v\in\C^n\setminus\{0\}\), define the directional boundary distance by
\[
 \delta_\Om(z;v)
 =\dist\bigl(z,\partial\Om\cap(z+\C v)\bigr),
 \qquad q(z;v)=\frac{|v|}{\delta_\Om(z;v)}.
\]
An affine complex disc centered at \(z\) in direction \(v\)
is contained in \(\Om\) if and only if it lies in every
supporting half-space. Computing its maximal radius in each
such half-space gives
\begin{equation}\label{eq:support}
 q(z;v)=\frac{|v|}{\delta_\Om(z;v)}=\sup_L\frac{|\mathrm dL(v)|}{h_L(z)},
 \qquad h_L=\Rea L,
\end{equation}
where \(L\) ranges over complex affine functions such that
\(h_L>0\) on \(\Om\) and \(h_L=0\) on a supporting
hyperplane. If the real supporting normals are normalized
to have unit length, then
\[
 \delta_\Om(z)=\inf_L h_L(z).
\]
Applying the Schwarz--Pick lemma to each map
\(L:\Om\to\{\Rea\zeta>0\}\), we obtain
\[
 \kOm(z;v)\ge\frac{|\mathrm dL(v)|}{2h_L(z)}.
\]
Taking the supremum over \(L\) in \eqref{eq:support} gives
\begin{equation}\label{eq:direction}
 q(z;v)\le 2\kOm(z;v).
\end{equation}

We also use the following estimate from
\cite[Proposition 5.1]{WZ}. Fix \(o\in\Om\) and, for
\(p\in\partial\Om\), write
\(p_s^{(o)}=(1-s)p+so\). If \(h_L\) supports
\(\Om\) at \(p\) and \(v=w+b(o-p)\), with \(b\in\C\)
and \(\mathrm dL(w)=0\), then
\begin{equation}\label{eq:normaldecomp}
 q(p_s^{(o)};v)\asymp
 \frac{|b|}{s}+q(p_s^{(o)};w),
 \qquad 0<s<1.
\end{equation}

\begin{proof}[Proof of Theorem~\ref{thm:optimalHolder}]
Assume first that (2) holds. By \eqref{eq:direction},
\[
 |v|\lesssim\delta_\Om(z)^\beta\kOm(z;v).
\]
Consequently, for \(0<\beta\le1\),
\[
 \ell_{\mathrm{Euc}}(\gamma)\lesssim L_\beta(\gamma)
 \lesssim\mathcal R(x,y)^{\beta-1}|x-y|
 \le |x-y|^\beta,
\]
which proves (1).

Conversely, suppose that (1) holds.
Fix \(p\in\partial\Om\), choose a supporting complex affine
function \(L\) at \(p\), and normalize it so that \(L(p)=0\),
\(h_L=\Rea L\) is positive on \(\Om\), and
\(\|\nabla_{\mathbb R}h_L\|_{\mathbb R^{2n}}=1\).
Fix an interior point \(o\in\Om\).
Since \(h_L(o)>0\), we have
\(\mathrm dL(o-p)\ne0\).
Let \(v\in\ker\mathrm dL\) be a unit vector. Take
\(0<s<1/e\) small, put
\(
 p_s=(1-s)p+so
\)
and for \(0\le u\le1\), set
\[
 \eta(u)=\sin(2\pi u),\qquad
 \gamma_s(u)=p_{se^u}+c \delta_\Om(p_s;v)\eta(u)v,
\]
where \(c>0\) is a sufficiently small constant independent of
\(p,s\), and \(v\).
Convexity gives
\[
 \delta_\Om(p_\tau;v)
 \ge\frac{1-\tau}{1-s}\,\delta_\Om(p_s;v)\gtrsim \delta_\Om(p_s;v),
 \qquad s\le\tau\le es.
\]
Since \(\delta_\Om(p_{se^u};v)\gtrsim \delta_\Om(p_s;v)\), we may
choose \(c>0\), independently of \(p,s,v\), sufficiently
small so that
\[
c \delta_\Om(p_s;v)|\eta(u)|<\delta_\Om(p_{se^u};v),
\qquad 0\le u\le1.
\]Consequently, \(\gamma_s(u)\in\Om\).

For any supporting affine function \(L'\), the affine
structure gives
\[
h_{L'}(p_\tau)
=(1-\tau)h_{L'}(p)+\tau h_{L'}(o)
\asymp h_{L'}(p_s),
\qquad s\le\tau\le es,
\]
uniformly in \(L'\). Moreover, by \eqref{eq:support}, we have
\(
\delta_\Om(p_s;v)|\mathrm dL'(v)|\le h_{L'}(p_s).
\)
Since
\[
h_{L'}(\gamma_s(u))
=h_{L'}(p_{se^u})
+c \delta_\Om(p_s;v)\eta(u)\Rea\mathrm dL'(v),
\]
choosing \(c>0\) sufficiently small gives
\(
h_{L'}(\gamma_s(u))
\asymp h_{L'}(p_{se^u})
\)
uniformly in \(L'\) and \(u\in[0,1]\).

Recall that
\(
\delta_\Om(z)
=\inf_{\|\nabla_{\mathbb R}h_{L'}\|=1}h_{L'}(z).
\)
Taking the infimum over normalized supporting
functions and the supremum in \eqref{eq:support},
respectively, we obtain
\[
\delta_\Om(\gamma_s(u))
\asymp\delta_\Om(p_{se^u})\asymp se^u,
\qquad
q(\gamma_s(u);v)\asymp q(p_{se^u};v).
\]
Consequently,
\[
\begin{aligned}
\kOm(\gamma_s(u);\gamma_s'(u))
\lesssim q(p_{se^u};se^u(o-p))
+c\delta_\Om(p_s;v)|\eta'(u)|q(p_{se^u};v)
\lesssim1.
\end{aligned}
\]
Thus
\[
K_\Omega(\gamma_s(u),\gamma_s(w))
\lesssim|u-w|,\qquad 0\le u,w\le1.
\]
On the other hand, applying the Schwarz--Pick lemma to
\(L:\Om\to\{\Rea\zeta>0\}\), we obtain
\[
 \KOm(z,w)
 \ge\frac12\left|\log\frac{h_L(w)}{h_L(z)}\right|.
\]
Since \(h_L(\gamma_s(u))=se^u h_L(o)\),
\[
 \KOm(\gamma_s(u),\gamma_s(w))
 \ge\tfrac12|u-w|,\qquad 0\le u,w\le1.
\]
this shows that \(\gamma_s\) is an \(M_0\)-quasigeodesic, where $M_0$ independent of \(p,s,v\).

The endpoints of \(\gamma_s\) are \(p_s\) and \(p_{es}\), so
\(|p_s-p_{es}|=O(s)\). Moreover, since
\(\int_0^1|\eta'(u)|\,\mathrm du=4\), we have
\[
 4c \delta_\Om(p_s;v)
 \le\ell_{\mathrm{Euc}}(\gamma_s)
       +(e-1)s|o-p|.
\]
Applying (1) with \(M=M_0\) yields
\[
 \delta_\Om(p_s;v)\lesssim \ell_{\mathrm{Euc}}(\gamma_s)+s
       \lesssim s^\beta+s\lesssim s^\beta.
\]
The constants are uniform in \(p\) and in the unit vector
\(v\in\ker\mathrm dL\).

Now let \(v=b(o-p)+w\), where \(b\in\C\) and
\(\mathrm dL(w)=0\). Applying the preceding estimate to every
unit vector in \(\ker\mathrm dL\), and then using
\eqref{eq:normaldecomp}, 
\[
 q(p_s;v)\gtrsim\frac{|b|}{s}
                  +\frac{|w|}{s^\beta}
             \gtrsim\frac{|v|}{s^\beta}.
\]
Since \(\dv(p_s)\asymp s\), this proves
\(\delta_\Om(p_s;v)\lesssim\dv(p_s)^\beta\) near the boundary.
The remaining points lie in a compact subset of \(\Om\), where
(2) follows from boundedness. This proves (2).
\end{proof}

\end{document}